\documentclass[reqno, 12pt]{amsart}
\usepackage{microtype}
\usepackage{dsfont}
\usepackage{amssymb}
\usepackage{mathrsfs}
\usepackage{enumitem}
\usepackage{comment}
\usepackage[backend=biber, style=alphabetic, url=false]{biblatex}
\usepackage[pdfstartview=FitH, pdfborder={0 0 0}, colorlinks=true, citecolor=blue, linkcolor=blue]{hyperref}
\usepackage{aliascnt}

\theoremstyle{plain}
\newtheorem{theorem}{Theorem}[section]

\newaliascnt{conjecture}{theorem}

\aliascntresetthe{conjecture}

\newaliascnt{corollary}{theorem}

\aliascntresetthe{corollary}

\newaliascnt{lemma}{theorem}
\newtheorem{lemma}[lemma]{Lemma}
\aliascntresetthe{lemma}

\newaliascnt{keylemma}{theorem}
\newtheorem{keylemma}[keylemma]{Key Lemma}
\aliascntresetthe{keylemma}

\newaliascnt{fact}{theorem}

\aliascntresetthe{fact}

\newaliascnt{claim}{theorem}

\aliascntresetthe{claim}

\newaliascnt{proposition}{theorem}

\aliascntresetthe{proposition}

\theoremstyle{definition}

\newaliascnt{definition}{theorem}

\aliascntresetthe{definition}

\newaliascnt{example}{theorem}

\aliascntresetthe{example}

\theoremstyle{remark}

\newaliascnt{remark}{theorem}
\newtheorem{remark}[remark]{Remark}
\aliascntresetthe{remark}

\numberwithin{equation}{section}

\begin{document}
\raggedbottom
\hypersetup{pdftitle={Volume comparison and rigidity for K\"{a}hler balls},pdfauthor={Jian Ge and Shimeng Zhang},urlcolor=blue}
\title[Volume comparison for K\"{a}hler balls]{Volume comparison and rigidity for K\"{a}hler balls}
\author[J.~Ge]{Jian Ge}
\address[Ge]{School of Mathematical Sciences, Laboratory of Mathematics and Complex Systems, Beijing Normal University, Beijing 100875, P. R. China.}
\email{jge@bnu.edu.cn}
\author[S.~Zhang]{Shimeng Zhang}
\address[Zhang]{School of Mathematical Sciences, Laboratory of Mathematics and Complex Systems, Beijing Normal University, Beijing 100875, P. R. China.}
\email{202531130043@mail.bnu.edu.cn}
\begin{abstract}
	A lower bound for holomorphic sectional curvature on a ball in a closed K\"{a}hler manifold gives a sharp upper bound for its volume. Equality at one radius characterizes the model ball up to pointed holomorphic isometry. The complex Monge--Amp\`{e}re equation converts a Hessian estimate on one complex line into a volume bound.
\end{abstract}
\maketitle

\section{Introduction}\label{sec:intro}

How large can a geodesic ball in a closed K\"{a}hler manifold be if its holomorphic sectional curvature is bounded below on the ball? We show that the corresponding complex space form gives the sharp upper bound at every radius.

Write $H(v)=\sec(v,Jv)$ for unit $v$. Let $X_\kappa^n$ be the simply connected complex space form of holomorphic sectional curvature $4\kappa$. Its diameter $D_\kappa$ is $\pi/(2\sqrt\kappa)$ for $\kappa>0$ and infinite otherwise. Let $s_\kappa$ solve $s''+\kappa s=0$, $s(0)=0$, $s'(0)=1$. Set $h(t)=s_\kappa(t)^2$ up to $D_\kappa$ and extend it constantly thereafter.

\begin{theorem}\label{thm:ball}
	Let $(X^n,g,J,\omega)$ be a closed connected K\"{a}hler manifold. Fix $q\in X$, $0<R<\infty$ and $\kappa\in\mathbb R$. If $H\ge4\kappa$ on $B(q,R)$, then
	\begin{equation}\label{eq:volume}
		\operatorname{Vol}_g B(q,R)\le\operatorname{Vol} B_{X_\kappa^n}(o, R)
		=\frac{\pi^n}{n!}h(R)^n .
	\end{equation}
	Equality holds if and only if there is a holomorphic isometry of the open balls taking $q$ to $o$. If equality holds with $\kappa>0$ and $R\ge D_\kappa$, then $X$ is holomorphically isometric to $X_\kappa^n$.
\end{theorem}

The open balls carry their intrinsic Riemannian metrics and may meet the cut locus. For the complete noncompact case see \autoref{rem:open}.

Our volume bound is absolute. Li and Wang \cite[Thms.~1.5, 1.6 and 1.8]{LW} proved relative comparison under a lower bound on holomorphic bisectional curvature. Ni and Zheng \cite[Cor.~1.3]{NZ} obtained relative comparison under $H\ge4\kappa$ and an orthogonal Ricci lower bound of $2(n-1)\kappa$. For $\kappa>0$, Nayatani \cite[Thm.~1]{Nay} and Fan, Xiong and Yang \cite[Thm.~1.7]{FXY} use $\operatorname{Ric}\ge2(n+1)\kappa g$ together with $H\ge4\kappa$. A Ricci lower bound alone gives relative comparison for small balls in the real analytic case \cite[Thm.~1.3]{Liu}.

If $X$ is complete and $H\ge2$ globally, then \eqref{eq:endpoint} gives $\operatorname{diam}X\le\pi/\sqrt2$, so $X$ is compact. Taking $\kappa=1/2$ and $R>\pi/\sqrt2$ in \autoref{thm:ball} yields $\int_X\omega^n\le(2\pi)^n$, with equality precisely for $\mathbb{CP}^n$ with the Fubini--Study metric of $H=2$. This is the $H\ge2$ case of Datar and Seshadri \cite[Cor.~1.2]{DS}. Xiong and Yang \cite[Thm.~1.1]{XY} assumed an additional lower bound on the conjugate radius.

Zhang \cite[Thm.~1.1]{Zhang} proved the same global bound and rigidity under $\operatorname{Ric}\ge(n+1)g$. Both cases follow from the mean RC curvature theorem of \cite{DS}. The bounds $H\ge2$ and $\operatorname{Ric}\ge(n+1)g$ are independent. For $n\ge2$, the product of $n$ projective lines of curvature $n+1$ has $\operatorname{Ric}=(n+1)g$ and $\min H=(n+1)/n<2$. Conversely, $\mathbb F_3$ admits $H\ge2$ after rescaling \cite{YZ}, although its first Chern class has degree $-1$ on the negative section.

\section{Proof of the main theorem}\label{sec:proof}

Let $X,q,R$ be as in \autoref{thm:ball} and write $t=d(q,\cdot)$. Set
\begin{equation*}
	\alpha=\omega/\pi,\qquad V(E)=\int_E\alpha^n=\frac{n!}{\pi^n}\operatorname{Vol}_g(E).
\end{equation*}
For a complex line $P$, let $\Delta_P$ denote the real Hessian trace on $P$.

Before $D_\kappa$ the model Jacobi factors are $s_{4\kappa}=h'/2$ in the direction $J\dot\gamma$ and $s_\kappa$ in the $2n-2$ transverse directions. Hence the model polar density and ball volume are
\begin{equation}\label{eq:model}
	j_0(t)=s_{4\kappa}(t)s_\kappa(t)^{2n-2},\qquad
	\operatorname{Vol}B_{X_\kappa^n}(o,T)=\frac{\pi^n}{n!}h(T)^n .
\end{equation}
For $0<T<D_\kappa$ consider the following radial function on the punctured model disk, extended by zero beyond its boundary.
\begin{equation}\label{eq:profile}
	F_T(r)=
	\begin{cases}
		\displaystyle\int_r^T\frac{2(h(T)-h(s))}{h'(s)}\,ds & 0<r<T,\\[4pt]
		0 & r\ge T .
	\end{cases}
\end{equation}
It has Laplacian two and vanishes to second order at the boundary. Indeed $h'F_T'=2(h-h(T))$ on $(0,T)$, so $F_T'<0$ there and
\begin{equation}\label{eq:ode}
	F_T''+\frac{h''}{h'}F_T'=2,\qquad
	F_T(r)=-h(T)\log r+O(1)\quad(r\downarrow0).
\end{equation}
The logarithmic coefficient is the area of the model disk divided by $\pi$.

We use radial Hessian comparison \cite{Liu16}, \cite[Thm.~1.1(ii)]{NZ} in support form, including at cut points.

Let $\gamma$ be a unit speed minimizing segment from $q$ to $x$ of length $0<\ell\le R$, with $\ell<D_\kappa$. Put $e=\dot\gamma(\ell)$. Extend $Je$ by $f(s)J\dot\gamma(s)$, $f(s)=h'(s)/h'(\ell)$, and extend vectors orthogonal to $Je$ by parallel transport times $s/\ell$. For small $v\in T_xX$, exponentiating its extension along $\gamma$ gives a regular curve from $q$ to $\exp_x v$. Its length $L(\exp_x v)$ is a smooth upper support for $d(q,\cdot)$ at $x$. We have $\nabla L=e$ by first variation and $\operatorname{Hess}L(e,e)=0$ by radial variation. The endpoints vary geodesically, so second variation gives
\begin{equation}\label{eq:index}
	\operatorname{Hess}L(Je,Je)
	=\int_0^\ell\big((f')^2-H(\dot\gamma)f^2\big)\,ds
	\le\frac{h''(\ell)}{h'(\ell)} .
\end{equation}
Here $f''+4\kappa f=0$ and $J\dot\gamma$ is parallel. The inequality is strict if $H(\dot\gamma)>4\kappa$ somewhere on $(0,\ell)$.

Fix $0<T\le R$ with $T<D_\kappa$. At $0<\ell<T$, $F_T(L)$ touches $F_T(t)$ from below since $F_T'<0$. On $P=\operatorname{span}\{e,Je\}$, \eqref{eq:index} and \eqref{eq:ode} give
\begin{equation*}
	\Delta_P F_T(L)=F_T''+F_T'\operatorname{Hess}L(Je,Je)
	\ge F_T''+\frac{h''}{h'}F_T'=2 .
\end{equation*}

We now convert this trace estimate into a volume bound. We allow general positive sets because the rigidity argument will enlarge the ball. With $d^c=i(\bar\partial-\partial)/(2\pi)$ we have $\Delta_P u=2\pi dd^cu(e,Je)$ for any orthonormal basis $e,Je$ of $P$.

\begin{keylemma}\label{lem:mass}
	Let $F\ge0$ be continuous on $X\setminus\{q\}$ with $F=-a\log t+O(1)$ near $q$, $a>0$. Set $E=\{F>0\}\cup\{q\}$. Suppose that at each $x\in E\setminus\{q\}$ a smooth function $G$ touches $F$ from below and satisfies $\Delta_P G(x)\ge2$ on some complex line $P\subset T_xX$. Then
	\begin{equation*}
		V(E)\le a^n .
	\end{equation*}
\end{keylemma}

\begin{proof}
	\emph{Excluding maxima in $E$.}
	Let $b>a$. Suppose a family of smooth functions $u_\epsilon$ satisfies $\alpha+dd^cu_\epsilon>0$, $\max_X u_\epsilon=0$ and, near $q$,
	\begin{equation*}
		u_\epsilon\le b\log\max\{t,\epsilon\}+C
	\end{equation*}
	with $C$ independent of $\epsilon$. For $\epsilon<\delta$ we have $u_\epsilon\le b\log\delta+C$ on $t\le\delta$ and $u_\epsilon+F\le(b-a)\log\delta+O(1)$ on $t=\delta$. Fix $\delta$ so small that both bounds are negative.

	If $u_\epsilon(x)=0$ at some $x\in E$, then $t(x)>\delta$ and $(u_\epsilon+F)(x)>0$. Thus $u_\epsilon+F$ attains a positive maximum on $\{t\ge\delta\}$ at a point where $t>\delta$ and $F>0$. There $u_\epsilon+G$ also has a local maximum. This is impossible since $\Delta_P u_\epsilon>-2$ on every complex line and $\Delta_P G\ge2$ on at least one. Hence all maxima of $u_\epsilon$ lie outside $E$.

	\emph{Forcing maxima into $E$.}
	If $V(E)>a^n$, choose $b>a$ with $b^n<V(E)$. Reserve mass $b^n$ to produce the logarithmic bound at $q$. Since
	\begin{equation*}
		V(X)-b^n>V(X\setminus E),
	\end{equation*}
	we can choose a smooth positive volume form $\Omega$ of the remaining mass $V(X)-b^n$ with $\Omega>\alpha^n$ on $X\setminus E$. Take a smooth cutoff equal to one there with integral less than $V(X)-b^n$ against $\alpha^n$, then add a positive constant to its density.

	For any smooth probability density $\nu_\epsilon$, Yau's theorem \cite{Yau} gives a smooth $u_\epsilon$ with $\max_Xu_\epsilon=0$ and
	\begin{equation*}
		\alpha+dd^cu_\epsilon>0,\qquad
		(\alpha+dd^cu_\epsilon)^n=\Omega+b^n\nu_\epsilon .
	\end{equation*}
	At a maximum of $u_\epsilon$ we have $dd^cu_\epsilon\le0$, so the left side is at most $\alpha^n$. Hence every maximum lies in $E$.

	\emph{Producing the logarithmic bound.}
	Choose a chart centered at $q$ whose image contains the closed unit ball. Following Demailly \cite[\S6]{Dem}, take $g_\epsilon$ smooth, convex and nondecreasing in $\log|z|$, constant near zero and equal to $\log|z|$ for $|z|\ge\epsilon$. As $dd^c\log|z|$ has rank $n-1$ off zero, $\nu_\epsilon=(dd^cg_\epsilon)^n$ is supported in $|z|\le\epsilon$ and extends smoothly by zero. On $|z|=1$ we have $d^cg_\epsilon=d^c(|z|^2/2)$ for $\epsilon<1$. By Stokes' theorem,
	\begin{equation*}
		\int_X\nu_\epsilon=\int_{|z|<1}\big(dd^c(|z|^2/2)\big)^n=1 .
	\end{equation*}
	Write $\alpha=dd^c\phi$ on the unit ball. An interior maximum of $u_\epsilon+\phi-bg_\epsilon$ would give $0<\alpha+dd^cu_\epsilon\le b\,dd^cg_\epsilon$. Taking top powers would then give $\Omega+b^n\nu_\epsilon\le b^n\nu_\epsilon$, contradicting $\Omega>0$. On the boundary $u_\epsilon\le0$ and $g_\epsilon=0$. Thus $u_\epsilon\le bg_\epsilon+O(1)$ uniformly. Since $g_\epsilon\le\log\max\{|z|,\epsilon\}$ and $|z|=O(t)$, the first step now excludes all maxima from $E$ for small $\epsilon$, a contradiction.
\end{proof}

Applying \autoref{lem:mass} to $F_T(t)$ with $a=h(T)$ gives
\begin{equation}\label{eq:subball}
	V(B(q,T))\le h(T)^n .
\end{equation}

Suppose $R\ge D_\kappa$ with $\kappa>0$. On any minimizing unit speed segment of length $D_\kappa$ from $q$, the field $s_{4\kappa}J\dot\gamma$ vanishes at both endpoints. Its index form satisfies
\begin{equation}\label{eq:endpoint}
	0\le\int_0^{D_\kappa}(4\kappa-H(\dot\gamma))s_{4\kappa}^2\,dt\le0 .
\end{equation}
Thus $H(\dot\gamma)=4\kappa$ along the segment and the field is Jacobi. No segment minimizes past $D_\kappa$, so $X\setminus B(q,D_\kappa)\subset\exp_q(D_\kappa S_qX)$ has measure zero. Letting $T\uparrow D_\kappa$ in \eqref{eq:subball} proves the bound for $R\ge D_\kappa$ and reduces equality to the case $R=D_\kappa$.

For rigidity we use an internally tangent ball. Strict comparison lets us enlarge this ball near the point of contact while shrinking $B(q,R)$.

\begin{lemma}\label{lem:extend}
	Let $R<D_\kappa$. Consider unit speed minimizers $\gamma$ of length $R$ from $q$ with $H(\dot\gamma)>4\kappa$ somewhere. Their endpoints $y$ admit neighborhoods $W_y$ such that for any finite union $U$ of these neighborhoods,
	\begin{equation}\label{eq:gain}
		V(B(q,T)\cup U)\le h(T)^n
	\end{equation}
	for all $T<R$ sufficiently close to $R$.
\end{lemma}

\begin{proof}
	For small $a>0$ put $p=\gamma(a)$ and $\ell=a+d(p,\cdot)$. Since $\ell\ge t$ and $\ell(y)=R$, the ball $B(p,R-a)$ lies in $B(q,R)$ and touches its boundary at $y$. The reversed segment from $y$ minimizes past $p$, so $\ell$ is smooth near $y$ even at a cut point of $q$. Apply \eqref{eq:index} from $p$ to $y$ with trial factor $h'(s-a)/h'(R-a)$. As $a\downarrow0$ the trial index form tends to a value strictly below $h''(R)/h'(R)$. By the index lemma, near $y$ on the complex line $P$ through $\nabla\ell$ we have $\Delta_P\ell<(h''/h')(\ell+a)$.

	In this neighborhood set $G_S=F_{S+a}(\ell+a)$ for $S$ near $R$ with $S+a<D_\kappa$. Since $|\nabla\ell|=1$, \eqref{eq:ode} gives $\Delta_P G_S\ge2$ where $G_S>0$. For $0<r<R$,
	\begin{equation*}
		F_{R+a}(r+a)<F_R(r).
	\end{equation*}
	Indeed $(h''/h')'=-1/s_{4\kappa}^2<0$, so the shift decreases $h'(u)/h'(s)$ for $u>s$. Integrate over $r<s<u<R$ and use \eqref{eq:profile}.

	Thus $G_R<F_R(t)$ on $\ell\le R$ except at $y$, since $t=\ell=R$ forces the path through $p$ to follow $\gamma$. On $\ell>R$, $G_S$ stays zero locally for $S$ near $R$. By compactness we can fix $S>R$ with $G_S\le F_T(t)$ near the boundary of a small ball about $y$ for all $T<R$ close to $R$. Inside, replace $F_T(t)$ by $\max\{F_T(t),G_S\}$, adding the cap $W_y$ cut out by $B(p,S-a)$. Finite maxima preserve the supports and the pole. Now apply \autoref{lem:mass}.
\end{proof}

\begin{proof}[Rigidity]
	Assume equality in \eqref{eq:volume} for $R\le D_\kappa$. Write $\gamma_v(t)=\exp_q(tv)$ and consider the set of directions
	\begin{equation*}
		A=\{v\in S_qX:d(q,\gamma_v(R))=R,\ H(\dot\gamma_v)=4\kappa\ \text{on }[0,R]\}.
	\end{equation*}
	For $v\in A$, $e=\dot\gamma_v$ minimizes $H$ along the ray. Yang's estimate \cite[Lem.~4.1]{YangMin} gives $\sec(e,w)+\sec(e,Jw)\ge2\kappa$ for each unit $w\perp e,Je$. See also \cite[Lem.~2.1]{CLZ} and \cite[Lem.~2.1]{Zhu}. Thus
	\begin{equation}\label{eq:transverse}
		\operatorname{Ric}(e,e)-H(e)\ge2(n-1)\kappa-\delta
	\end{equation}
	with $\delta=0$ on $A$, and for any $\delta>0$ on a neighborhood of $A$ throughout $[0,R]$ by compactness.

	Along each such geodesic, \eqref{eq:transverse} gives the following estimate for the polar density $j(t,v)$ before the cut point and for $0<t<R$.
	\begin{equation}\label{eq:density}
		\frac{d}{dt}\log\frac{j(t,v)}{j_0(t)}
		\le\delta\int_0^t\frac{s_\kappa(u)^2}{s_\kappa(t)^2}\,du\le\delta t .
	\end{equation}
	Indeed $(\log j)'$ is the sum of the normal Jacobi index forms. Use the trial factors $s_{4\kappa}(u)/s_{4\kappa}(t)$ along $Je$ and $s_\kappa(u)/s_\kappa(t)$ transversely in a parallel frame. The index lemma, $H\ge4\kappa$ and \eqref{eq:transverse} give the first inequality. Use monotonicity of $s_\kappa$ for the second. As $j/j_0\to1$ at the center, $j\le e^{\delta t^2/2}j_0$.

	If the closed set $A$ is proper, choose $\delta>0$ small and an open neighborhood $O$ of $A$ satisfying \eqref{eq:transverse} with $e^{\delta R^2/2}|O|<|S_qX|$ in spherical measure. The endpoints of rays outside $O$ minimizing to $R$ form a compact set, empty for $R=D_\kappa$ by \eqref{eq:endpoint}. Cover it by finitely many $W_y$ from \autoref{lem:extend} with union $U$.

	For $T<R$ close to $R$, all minimizing segments to the remaining shell start in $O$. Otherwise a limiting endpoint would belong to both $U$ and its closed complement. Equality at $R$, \eqref{eq:gain} (or \eqref{eq:subball} if $U=\varnothing$) and polar integration using \eqref{eq:model} give
	\begin{equation*}
		1\le\frac{V\big(B(q,R)\setminus(B(q,T)\cup U)\big)}{h(R)^n-h(T)^n}
		\le e^{\delta R^2/2}\frac{|O|}{|S_qX|}<1 .
	\end{equation*}

	Hence $A=S_qX$. All rays minimize to $R$ and $j\le j_0$ by \eqref{eq:density} with $\delta=0$. Equality of volumes forces $j=j_0$ before $R$. By equality in the index lemma each trial field is Jacobi, so the Gauss lemma identifies the polar metric with the model. Any unitary identification at the centers induces an isometry of the open balls via the exponential maps. It is holomorphic since the complex structures are parallel.

	For $R=D_\kappa$ the ball is dense, so $H\equiv4\kappa$ on $X$ by continuity. The universal cover is $X_\kappa^n$ and equality of total volumes forces degree one. This also settles $R>D_\kappa$. The converse is immediate.
\end{proof}

\section{Extensions}\label{sec:extensions}

An AI system developed the following two extensions of \autoref{thm:ball} and an alternative proof of Zhang's theorem. We omit the proofs.

\begin{remark}[Open manifolds]\label{rem:open}
	\autoref{thm:ball}, including rigidity, holds on complete connected noncompact K\"{a}hler manifolds under the same curvature bound on $B(q,R)$ alone.
\end{remark}

\begin{remark}[Volume growth]\label{rem:growth}
	On a complete K\"{a}hler manifold $X^n$ with $H\ge0$ outside a compact set, $\operatorname{Vol}_g B(q,R)=O(R^{2n})$ for every $q\in X$. If $H\ge0$ everywhere, then $\operatorname{Vol}_g B(q,R)\le\pi^n R^{2n}/n!$ for all $R>0$.
\end{remark}

\begin{remark}[Ricci lower bound]\label{rem:zhang}
	The Monge--Amp\`{e}re method gives Zhang's total volume bound and rigidity \cite[Thm.~1.1]{Zhang} for closed connected K\"{a}hler manifolds with $\operatorname{Ric}\ge(n+1)g$.
\end{remark}

AI Usage: The proof of the main theorem was developed by the authors. We then uploaded our draft to an AI tool for language polishing and suggestions, and it rapidly generated the three extension theorems stated in Section 3 as well as polished the English in several places. Current simple proof of Lemma2.2 is also suggested by AI.

\renewcommand*{\bibfont}{\fontsize{9}{11.5}\selectfont\raggedright}
\setlength{\biblabelsep}{0.7em}
\setlength{\bibitemsep}{0pt}
\printbibliography

\end{document}